\documentclass[12pt,reqno]{amsart}

\newtheorem{theorem}{Theorem}
\newtheorem{conjecture}{Conjecture}
\newtheorem{lemma}[theorem]{Lemma}

\begin{document}

\title{Evidence for conjectures regarding the Beurling-Ahlfors Transform}

\author{Stephen Montgomery-Smith}

\begin{abstract}  The Beurling-Ahlfors Tranform $B$ takes suitably bounded functions on $\mathbb C$ to functions on $\mathbb C$ via the formula 
$\widehat{Bf}(\zeta) = (\zeta / \bar \zeta) \hat f(\zeta)$.
A long standing conjecture states that for $1 < p < \infty$, the operator norm on $L_p(\mathbb C)$ is $\max\{p, p/(p-1)\}$.  This paper provides evidence supporting an even stronger conjecture involving what we shall call equal-norm-convex functions, which are related to the concept of rank-one-convex functions.  This paper should be regarded as a continuation of earlier work with Al Baernstein \cite{baernstein-montgomery-smith}.

Since this paper was submitted, the author has been told about the paper \cite{all}, which completely solves the $L_p$ conjecture.
\end{abstract}

\maketitle

The Beurling-Ahlfors operator is defined upon $L_2(\mathbb C)$ by the
multiplier
\begin{equation}
\widehat{Bf}(\zeta) = {\zeta \over \bar\zeta} \hat f(\zeta) .
\end{equation}
This operator plays an important role in the study of quasiconformal
mappings in two dimensions.  By adapting the usual theorems from 
singular integrals, it can be shown that $B$ extends to a bounded operator
on $L_p(\mathbb C)$ for $1<p<\infty$.

The goal here is to obtain the best constant for the norm of the operator
on $L_p(\mathbb C)$, that is, we are looking for the least number $c_p$ such that
${\|Bf\|}_p \le c_p {\|f\|}_p$.  Iwaniec \cite{iw} showed that
$c_p$ is at least $(p^*-1)$, where $p^* = \max\{p,p/(p-1)\}$, 
and conjectured that this last quantity is the actual value of $c_p$.

Since this paper was submitted, the author has been told about the paper \cite{all}, which completely solves this.  It, and related conjectures are important for several
reasons.
Firstly, a positive solution
to this problem would solve affirmatively a conjecture of Gehring and Reich
\cite{gere}
concerning the area distortion of quasiconformal maps.  This
last problem was solved by Astala \cite{as} (see also \cite{erha}).
Thus Iwaniec's conjecture can be seen as a strengthening of Astala's result.

Secondly, there is a broader problem concerning rank one functions
that we will shortly describe, whose positive solution would imply
the solution to Iwaniec's conjecture.  This problem, stated by
Dacorogna \cite{da} is easily stated, but very resistant to either
a proof or counterexample.  This problem arose out of studying elasticity
and variational methods.  The connection between the two problems is
via methods obtained by Burkholder \cite{bu} for obtaining best constants
for martingale inequalities.

Thirdly, exponential estimates of the tail distribution for $Bf$
would also arise from the positive solution to the rank one conjecture.

Fourthly, if this problem can be solved, then it is likely that these
methods will apply to the higher dimensional Beurling Ahlfors operators 
defined by Donaldson and Sullivan \cite{dosu} (see also Ba\~nuelos
and Lindeman II \cite{bali}).  In that case, one will obtain $(1,1)$
weak type estimates whose constants do not depend upon dimension.
As a consequence, one would obtain such estimates for compositions
of any two Reisz transforms, representing a breakthrough in singular
integrals.

There are several ways to understand the Beurling-Ahlfors operator.
For example, one has the formula
$$ B = R_1^2 - R_2^2 + 2iR_1 R_2 ,$$ 
where $R_1$ and $R_2$
are the two Reisz transforms on $\mathbb R^2$ (here we identify $\mathbb R^2$ with
$\mathbb C$).  Using this formula, and using ideas of Gundy and Varopoulos \cite{guva}
and Burkholder \cite{bu}, Ba\~nuelos and 
Wang \cite{bawa} were
able to show that $c_p \le 4 (p^*-1)$.  (Ba\~nuelos
and Lindeman II \cite{bali} were able to reduce this value slightly.)
Central to their
approach was the use of stochastic integrals, and conditional expectations.
The problem with their approach is that
a conditional expectation is hardly ever norm preserving on 
$L_p$.

Another way to understand the Beurling-Ahlfors operator is to see that if 
$u:\mathbb R^2 \to \mathbb C$ is differentiable with compact support, then
if $\partial u = f$, then $\bar\partial u = Bf $.  Here
\begin{eqnarray*}
  \partial u     &=& {\textstyle {1\over2}} (u_x - i u_y) \\
  \bar\partial u &=& {\textstyle {1\over2}} (u_x + i u_y), 
\end{eqnarray*}
$x$ and $y$ represent the first and second coordinate of a point
in $\mathbb R^2$, and $u_x$ and $u_y$ represent the partial derivatives
of $u$ with respect to $x$ and $y$ respectively.  It is precisely
this property that makes the Beurling-Ahlfors operator so useful to
the study of quasi-conformal maps.
In this way, Iwaniec's conjecture can be rewritten as follows.

\begin{conjecture}[Iwaniec's Conjecture]
If $u:\mathbb C\to\mathbb C$ is smooth and compactly supported, then
$$ {\|\bar\partial u\|}_p \le (p^*-1) {\|\partial u\|}_p .$$
\end{conjecture}

\noindent
One possible approach to solving this problem is to apply methods of Burkholder
\cite{bu}, where he obtains $(p^*-1)$ as the best constant for certain
martingale inequalities.  The approach is to consider the functions
$$ U_p(x,y) = ((p^*-1)|x| - |y|)(|x| + |y|)^{p-1} ,$$
where $x$ and $y$ are elements of some Hilbert space.  Burkholder shows
that 
$$ U_p(x,y) \le \alpha_p ((p^*-1)^p|x|^p - |y|^p) ,$$
where $\alpha_p>0$ depends only upon $p$
(and indeed is given by an explicit formula).
Hence it is sufficient to show that
$$ \int_{\mathbb R^2} U_p(\partial u, \bar\partial u) \, dx \, dy \ge 0 .$$
In order to prove this last inequality, one hopes to use the other
property noticed by Burkholder, that $U_p$ is {\em equal norm convex}.
That is, if $|u| = |v|$, then the map
$$ t \mapsto U_p(x+tu,y+tv) $$
is a convex function.  Thus we have the following conjecture.

\begin{conjecture}[Equal-Norm Conjecture]  Suppose that
$U(x,y)$ is equal norm convex with $U(0,0) = 0$.
Suppose that $u:\mathbb C\to\mathbb C$ is smooth and compactly supported.
Then
$$ \int_{\mathbb R^2} U(\partial u, \bar\partial u) \, dx \, dy \ge 0 .$$
\end{conjecture}

\noindent
In fact, Burkholder considers several equal norm convex functions.
For example
$$ L(x,y) = \begin{cases}
  |x|^2 - |y|^2 & \text{if $|x| + |y| < 1$} \\
  2 |x| - 1 & \text{if $|x| + |y| \ge 1$} \end{cases} $$
is used to demonstrate $(1,1)$ weak type inequalities.  In fact, this
function, and its related equal norm convex function 
$$ \tilde L(x,y) = L(y,x) + |x|^2 - |y|^2 $$
are related to $U_p$ via the formulae:
$$ U_p(x,y) = \begin{cases}
   \displaystyle
   \beta_p \int_0^\infty t^{p-1} L(x/t,y/t) \, dt & \text{if $1<p<2$} \\
   \displaystyle
   \beta_p \int_0^\infty t^{p-1} \tilde L(x/t,y/t) \, dt & \text{if $p>2$} , \end{cases} $$
where $\beta_p$ depends only upon $p$ (and may be expressed explicitly).
Thus, in order to solve Iwaniec's conjecture, it is sufficient to
show the equal norm conjecture for $U = L$, or equivalently, for
$U = \tilde L$.

In joint work with Al~Baernstein \cite{baernstein-montgomery-smith}, 
the principal investigator has shown
some of these conjectures in special cases.  The equal norm
conjecture has been shown for $U_p$ and $L$ in the case when
$$ u(z) = f(r) \exp(\pm i \theta) $$
where $z = r e^{i\theta}$ is the expression of a complex number in polar
coordinates, and $f$ is a suitably bounded function.  For the special
case $U = U_p$, the equal norm conjecture has been shown for a wider
variety of functions, for example, when $u$ is harmonic on
$\mathbb C \setminus \{ |z| = 1 \}$, and when 
$u(z) = F(f(r) \exp(i \theta))$, where either $F$ or $\bar F$ is
a holomorphic function.

A related conjecture, stated by Dacorogna \cite{da},
is the following.  A function $V:\mathbb R^{m\times n} \to \mathbb R$ is called
{\em rank one convex\/} if for all vectors
$u_1,\dots,u_m,v_1,\dots,v_m \in \mathbb R^n$ such that the matrix
$[v_1,\dots,v_m]$ is rank one, one has that the function
$$ t \mapsto V(u_1+t v_1,\dots,u_m+t v_m) $$
is convex.  A function $V:\mathbb R^{m\times n} \to \mathbb R$ is called
{\em quasi-convex\/} if whenever $f_1,\dots,f_m:\mathbb R^n \to \mathbb R$
are compactly supported smooth functions, and $w_1,\dots,w_m \in \mathbb R^n$, then
$$ \int_{\mathbb R^n} V(w_1+\nabla f_1,\dots,w_m+\nabla f_m) 
   - V(w_1,\dots,w_m) \, d^n x \ge 0 .$$

\begin{conjecture}[Rank One Conjecture]
Every rank one convex function $V:\mathbb R^{m\times n} \to \mathbb R$
is quasi-convex.
\end{conjecture}

It is known that the conjecture is false if $m \ge 3$
\cite{sv}, or if $m = 2$ and $n$ is sufficiently large \cite{cassese}.  Clearly it is true if $m=1$.  
Thus remains the case $m=2$ and $n$ small.  In fact, it is an easy matter
to see that the case $m=n=2$ is equivalent to the
equal norm conjecture.  (This follows because two complex
numbers $a$ and $b$ are parallel if and only if 
$|a+ib| =  |a-ib|$.)

A function $U:\mathbb C \times \mathbb C \to \mathbb R$ is said to be \emph{equal-norm-convex} if it is continuous, and for all $a,b,c,d \in \mathbb R^n$ with $|c| = |d|$ that
the map $t \mapsto U(a+tc,b+td)$ is convex.

A function $V:\mathbb C \times \mathbb C \to \mathbb R$ is said to be \emph{rank-one-convex} if it is continuous, and for all $a,b,c,d \in \mathbb R^n$ with $c \parallel d$ that
the map $t \mapsto V(a+tc,b+td)$ is convex.

Note
\begin{multline}
\label{rank one equal norm equiv}
\text{$(a,b) \mapsto U(a,b)$ is equal-norm-convex} \\ \Leftrightarrow \text{$(a,b) \mapsto U(\tfrac12(a+b), \tfrac1{2i}(a-b))$ is rank-one-convex.}
\end{multline}
equivalently
\begin{multline}
\label{rank one equal norm equiv 2}
\text{$(a,b) \mapsto V(a,b)$ is rank-one-convex} \\ \Leftrightarrow \text{$(a,b) \mapsto V(a+ib, a-ib)$ is equal-norm-convex.}
\end{multline}

A well known conjecture is the following.

\begin{conjecture}
\label{conj rank one}
If $u:\mathbb C \to \mathbb C$ is smooth with compact support, and if $U:\mathbb C \times \mathbb C \to \mathbb R$ is rand-one-convex with $U(0,0) = 0$, then
$$ \int_\mathbb C U\bigl(\nabla f, \nabla g\bigr) \, dz \ge 0 .$$
\end{conjecture}

It immediately follows by statements~\eqref{rank one equal norm equiv} and~\eqref{rank one equal norm equiv 2} that the following conjecture is equivalent.

\begin{conjecture}
\label{conj equal norm}
If $f, g:\mathbb C \to \mathbb C$ are smooth with compact support, and if $U:\mathbb C \times \mathbb C \to \mathbb R$ is equal-norm-convex with $U(0,0) = 0$, then
$$ \int_\mathbb C U\bigl(\partial_{\bar z} u(z), \partial_z u(z)\bigr) \, dz \ge 0 .$$
\end{conjecture}

By using convolution mollification's, we may
suppose that $U$ is smooth.

We write $\nabla_1 U$ to mean differentiation in the first coordinate,
and $\nabla_2 U$ to mean differentiation in the second coordinate.  Complex numbers will always be $z = x + iy = r e^{i\theta}$.

\begin{conjecture}
\label{conj main}
If $g:(0,\infty) \to \mathbb C$ is $C^1$ with compact support, $m \in \mathbb Z$,
$u(re^{i\theta}) = g(r) e^{i m \theta}$, and $U:\mathbb C\times \mathbb C\to\mathbb R$ is
equal-norm-convex with $U(0,0) = 0$, then
$$ \int_\mathbb C U\bigl(\partial_{\bar z} u(z), \partial_z u(z)\bigr) \, dz \ge 0 .$$
\end{conjecture}

From this result one could derive $L_p$ estimates, weak $(1,1)$ estimates,
and $L_\infty$-exponential type estimates using ideas of Burkholder.

First some formulas.
\begin{align*}
\partial_z u(z) &= \frac12 \left(\frac{\partial u}{\partial x} - i \frac{\partial u}{\partial y} \right) = \frac12 e^{-i\theta} \left(\frac{\partial u}{\partial r} - \frac ir \frac{\partial u}{\partial \theta}\right) ,\\
\partial_{\bar z} u(z) &= \frac12 \left(\frac{\partial u}{\partial x} + i \frac{\partial u}{\partial y} \right) = \frac12 e^{i\theta} \left(\frac{\partial u}{\partial r} + \frac ir \frac{\partial u}{\partial \theta}\right) .
\end{align*}
Hence if $u(re^{i\theta}) = g(r) e^{i m \theta}$, then
\begin{align*}
\partial_z u(z) &= \frac12 e^{i(m-1)\theta} \left(g'(r) + \frac{m g(r)}r\right) ,\\
\partial_{\bar z} u(z) &= \frac12 e^{i(m+1)\theta} \left(g'(r) - \frac{m g(r)}r\right) .
\end{align*}

In order to show this result, let us start with the following result.

\begin{lemma}  If $U:\mathbb R^n \times \mathbb R^n \to \mathbb R$ is equal-norm-convex, if $\nabla_1 U(0,b) = 0$, and if $U(0,b) = L(b)$, then
$$ U(a,b) \ge L(a+b) - a\cdot \nabla L(a+b) .$$
\end{lemma}

\begin{proof}
Since the map $t \mapsto U(a-ta, b+tb)$ is convex, we have that
$$ U(a,b) \ge U(0,a+b) + a \cdot \nabla_1 U(0,a+b)
   - a \cdot \nabla_2 U(0,a+b) .$$
\end{proof}

\begin{lemma}
\label{special case}
Suppose that $U:\mathbb R^n \times \mathbb R^n \to \mathbb R$ is equal-norm-convex, and that $\nabla_1 U(0,b) = 0$, and that $U(0,0) = 0$.  
Suppose also that
$g:(0,\infty) \to \mathbb R^n$ is $C^1$ with compact support.  Then
$$ \int_0^\infty U\left(g'(r) - \frac{g(r)}r,-g'(r) - \frac{g(r)}r\right) r \, dr \ge 0 .$$
\end{lemma}

\begin{proof}
\begin{align*}
   &r U \left(g'(r) - \frac{g(r)}r,-g'(r) - \frac{g(r)}r\right) \\
   &\ge
   r \left(L\left(-2\frac{g(r)}r\right) - \left(g'(r) - \frac{g(r)}r\right) \cdot \nabla L\left(-2\frac{g(r)}r\right)\right) \\
   &=
   \frac{d}{dr} \left( \frac{r^2}{2} L\left(-2\frac{g(r)}r\right) \right) .
\end{align*}
\end{proof}

\begin{theorem}
Conjecture~\ref{conj main} is true for $ m = \pm 1$ or $m = 0$.
\end{theorem}

\begin{proof}
Let us first consider the case $ m = 1 $.
Then
\begin{align*}
   \partial_z u &= \frac12 \left(g'(r) + \frac{g(r)}r \right) \\
   \partial_{\bar z} u &= \frac12 e^{2i \theta} \left(g'(r) - \frac{g(r)}r\right) .
\end{align*}
Write 
$$ V(x,y) = U(\tfrac12 e^{2 i \theta} x, - \tfrac12 y) + U( - \tfrac12 e^{2 i \theta} x, - \tfrac12 y) $$  
Then $V$ is equal-norm-convex with
$\nabla_1 V(0,y) = 0$ and $V(0,0) = 0$.  Apply Lemma~\ref{special case} and integrate over
$\theta$, and the result follows.

The case $ m = -1 $ follows by considering
$$ U (\partial_{\bar z} u, \partial_z u) =
\tilde U(\overline{\partial_z u}, \overline{\partial_{\bar z} u})
=
\tilde U(\partial_{\bar z} \bar u, \partial_z \bar u) , $$
where
$$ \tilde U(a,b) = U(\bar b, \bar a) .$$

The case $m = 0$ comes from noting that
$$ \int_{0}^{2\pi} U\left(\tfrac12 e^{i\theta} g'(r), \tfrac12 e^{i\theta} g'(r)\right) \, d\theta
= \int_{0}^{2\pi} U\left(-\tfrac12 e^{i\theta} g'(r), -\tfrac12 e^{i\theta} g'(r)\right) \, d\theta $$
using the substitution $\theta \mapsto \theta+\pi$, and then seeing that
$$ U\left(\tfrac12 e^{i\theta} g'(r), \tfrac12 e^{i\theta} g'(r)\right) + U\left(-\tfrac12 e^{i\theta} g'(r), -\tfrac12 e^{i\theta} g'(r)\right) \ge U(0,0) .$$

\end{proof}

We will say that an equal-norm-convex function $U(\mathbb R^n,\mathbb R^n) \to \mathbb R$ is \emph{good} if whenever $L(b) = U(0,b)$, then
$$ L(b) - \tfrac12 b \cdot \nabla L(b) \ge 0 .$$
For example, consider the functions $L$ and $U_p$.  Although these functions are not differentiable, any suitable mollifications of $U_p(b,a)$ for $1 < p \le 2$, $U_p(a,b)$ for $2 \le p < \infty$, $L(b,a)$, and $\tilde L(a,b)$ are good, equal-norm-convex functions.

\begin{lemma}
\label{special case 2}
Suppose that $U:\mathbb R^n \times \mathbb R^n \to \mathbb R$ is a good equal-norm-convex, and that $\nabla_1 U(0,b) = 0$, and that $U(0,0) = 0$.  
Suppose also that
$g:(0,\infty) \to \mathbb R^n$ is $C^1$ with compact support.  Then for all $m \in \mathbb Z$, $|m| > 1$, we have
$$ \int_0^\infty U\left(g'(r) - \frac{mg(r)}r,-g'(r) - \frac{mg(r)}r\right) r \, dr \ge 0 .$$
\end{lemma}

\begin{proof}
\begin{align*}
   &r U \left(g'(r) - \frac{mg(r)}r,-g'(r) - \frac{mg(r)}r\right) \\
   &\ge
   r \left(L\left(-2\frac{mg(r)}r\right) - \left(g'(r) - \frac{mg(r)}r\right) \cdot \nabla L\left(-2\frac{mg(r)}r\right)\right) \\
   &=
   \frac{d}{dr} \left( \frac{r^2}{2m} L\left(-2\frac{mg(r)}r\right) \right) \\
   &\phantom{{}={}} + r \frac{m-1}m \left(L\left(-2\frac{mg(r)}r\right) + \frac{mg(r)}r \cdot \nabla L\left(-2\frac{mg(r)}r\right)\right) .
\end{align*}
\end{proof}

\begin{theorem} Conjecture~\ref{conj main} is true for all $m \in \mathbb Z$ if $U$ is good.
\end{theorem}

This is enough to derive $L_p$ estimates, and weak $(1,1)$ estimates using ideas of Burkholder.  I should check to see if this is good enough to derive $L_\infty$-exponential type estimates.

\begin{proof}
We only need to consider the cases $|m| > 1$.  In order to apply Lemma~\ref{special case 2}, we only need to show that the function
$$ V(a,b) = \int_0^{2\pi} U\left(\tfrac12 e^{(m+1)\theta} a, \tfrac12 e^{(m-1)\theta} b\right) \, d\theta $$
satisfies $\nabla_1 V(0,b) = 0$.  This follows easily from the identity
$$ V(a,b) = \frac1{|m+1|} \sum_{k=1}^{|m+1|} V\left(a, \exp\left(2 \pi i \tfrac{(m-1)k}{m+1} \right)b \right) $$
which follows by making the substitution $\theta \mapsto \theta + 2 \pi \tfrac{k}{m+1}$ in the integral definition of $V$.

\end{proof}

\section*{End note}

The author does not intend to publish this in a peer reviewed journal, since he is retired.  For this reason, little effort has been made to search the recent literature.  But if anyone contacts the author asking to have a reference added, he will make every consideration.

\end{document}